\documentclass[aps,prl,reprint,amsmath,amssymb]{revtex4-2}
\usepackage{graphicx}
\usepackage{xcolor}
\usepackage[hidelinks]{hyperref}
\hypersetup{pdftitle={When Does Loop Topology Determine Synchronization?},pdfauthor={Ruiwu Niu}}
\DeclareMathOperator{\Log}{Log}
\begin{document}
\title{When Does Loop Topology Determine Synchronization?}
\author{Ruiwu Niu}
\email{rniu@hksyu.edu}
\affiliation{Department of Data Science and Digital Innovation, Hong Kong Shue Yan University, Hong Kong SAR, China}
\begin{abstract}
Does a ring of interacting nodes synchronize exactly when its initial loop can shrink to a point? We study a ring of $N\ge3$ nodes on a closed Riemannian manifold. Each node moves toward its two neighbors along shortest geodesics. Fix a length $a>0$ no greater than the injectivity radius. We prove that this test holds for every initial polygon with edges shorter than $a$ if and only if every nonconstant contractible closed geodesic has length at least $Na$. Outside this range of edge lengths, a single switch between shortest paths on a torus of revolution can create or erase winding. Rings with identical initial winding and azimuths can then have opposite outcomes.
\end{abstract}
\maketitle

\begin{figure*}[t]
\includegraphics[width=\textwidth]{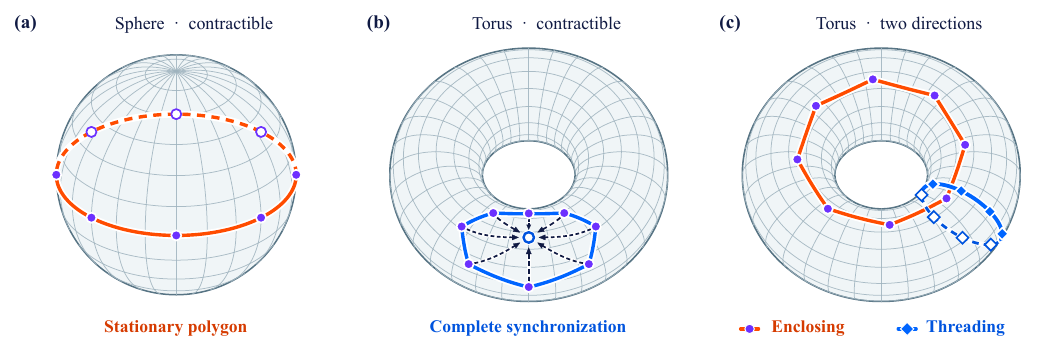}
\caption{\label{fig:loops}An eight-node ring with shortest geodesic edges. (a) The two pulls at each node cancel on a contractible great circle. (b) The arrows trace convergence to a common state (open circle). (c) Two alternative initial configurations on the same torus. The orange loop (circles) winds once around the central hole. The blue loop (diamonds) threads the hole and wraps once around the tube. Neither ring synchronizes. Crossings add no vertices. Dashed arcs and open markers indicate the far side in (a) and (c). In (b) and (c), all initial edges are shorter than $1.41$ tube radii, below the injectivity radius $\pi$ in these units. OpenAI Codex assisted with the code that computes and projects the geodesics.}
\end{figure*}

\textit{The question.}---Place eight points at equal intervals on the equator of a sphere. Each point attracts its two neighbors along the shortest arcs with a force proportional to the arc length. The two pulls cancel at every point, even though the equator can shrink continuously to a point. On a torus, the same ring can collapse if it starts in a small patch. Yet all eight nodes can share the same azimuth and still remain apart if the ring wraps around the tube [Fig.~\ref{fig:loops}]. When does the topology of the initial loop predict the outcome?

Linear stability theory tracks small perturbations of synchronized motion~\cite{Pecora}. In oscillator rings, initial states with different winding numbers can lie in the same basin of attraction~\cite{Denes,Delabays,Groisman}. The graph specifies which nodes interact. On a manifold, the metric determines the paths along which they attract one another~\cite{Tron,Aydogdu}. For a fixed ring, these paths can form topologically distinct loops as we vary the initial states.

Let $C_N$ be the undirected cycle on $N\in\{3,4,\ldots\}$ nodes, with indices $i,j\in\{1,\ldots,N\}$ taken modulo $N$. Let $(M,g)$ be a smooth, connected Riemannian manifold of positive dimension, compact and without boundary. The metric $g$ defines the geodesic distance $d_g\colon M\times M\to[0,\infty)$ and the inner product $\langle\cdot,\cdot\rangle$ and norm $\|\cdot\|$ on each tangent space $T_xM$ at $x\in M$. For $x'\in M$ outside the cut locus of $x$, the Riemannian logarithm $\Log_x x'\in T_xM$ is the initial tangent of the minimizing geodesic from $x$ to $x'$ parametrized at constant speed on $[0,1]$. In particular, $\Log_x x=0$.\par At time $t\ge0$, node $i$ has state $x_i(t)\in M$ and velocity $\dot x_i=dx_i/dt$. With common coupling rate $K>0$ and no intrinsic drift or distance cutoff, the nodes obey
\begin{equation}
 \dot x_i=K\big(\Log_{x_i}x_{i-1}+\Log_{x_i}x_{i+1}\big).
 \label{eq:motion}
\end{equation}
At the cut locus, a minimizing geodesic can lose uniqueness or smooth dependence on its endpoints. We call the configuration $X=(x_1,\ldots,x_N)\in M^N$ regular if no node lies on a neighbor's cut locus.

Joining successive states of a regular configuration gives a loop $\gamma_X\colon S^1\to M$, where $S^1$ is the circle. We call the loop contractible if we can deform it continuously to a point without fixing a base point. Complete synchronization means that all nodes converge to a single point $x_*\in M$. If the state records only an observable, synchronization refers to that observable.

For an intrinsic coupling with a smooth cutoff, Markdahl~\cite{Markdahl} showed that a cycle tracing a noncontractible loop prevents synchronization under a bound on the total initial energy. He also constructed equilibria on closed geodesics. Representing these geodesics by short segments is standard in the study of discrete energies~\cite{Sormani,Adelstein,Epstein,Extension}. Related questions arise in directed pursuit~\cite{Afsari,Gekhtman} and heat flow for continuous loops~\cite{Choi}. We determine when contractibility also guarantees synchronization for \emph{every} initial state of a bidirectional ring under a bound on individual edge lengths.

\textit{The synchronization criterion.}---Let $\ell_i=d_g(x_i,x_{i+1})$ be the length of edge $i$, $L=\max_i\ell_i$ the maximum edge length, and $D=\max_{i,j}d_g(x_i,x_j)$ the diameter of the node set. All are nonnegative. Let $\rho>0$ be the injectivity radius of $M$. Define $s_0(M,g)\in(0,\infty]$ as the infimum of the lengths of nonconstant contractible closed geodesics, counting multiple traversals. These geodesics close in both position and velocity. Set $s_0=\infty$ if none exist.

\emph{Theorem.} Fix $a\in(0,\rho]$. Every initial configuration with $L(0)<a$ has a unique global forward solution with $L(t)\le L(0)$. If $D(t)\to0$ as $t\to\infty$, the nodes converge to a common point. The equivalence
\begin{equation}
 \gamma_{X(0)}\text{ is contractible}\quad\Longleftrightarrow\quad
 D(t)\to0\quad(t\to\infty)
 \label{eq:test}
\end{equation}
holds for \emph{every} such initial configuration if and only if
\begin{equation}
 \boxed{Na\le s_0(M,g).}
 \label{eq:threshold}
\end{equation}
Taking $a=\rho$ gives the sharp condition $N\rho\le s_0$ for all $L(0)<\rho$. The factor $N$ counts the segments available to trace a closed geodesic. If $Na>s_0$, at least one contractible polygon fails to synchronize. The theorem makes no prediction about the fraction that synchronize.

\emph{Proof.} For each edge, write $e_i=\ell_i^2/2\ge0$. The first variation of squared distance gives
\begin{equation}
 \dot e_i=K(e_{i-1}-2e_i+e_{i+1})
 -\frac{\|\dot x_i\|^2+\|\dot x_{i+1}\|^2}{2K}.
 \label{eq:local}
\end{equation}
Indeed, put $u=\Log_{x_i}x_{i+1}$ and $w=\Log_{x_i}x_{i-1}$ in $T_{x_i}M$. Endpoint $i$ contributes $-\langle u,K(u+w)\rangle=K(e_{i-1}-e_i)-\|\dot x_i\|^2/(2K)$. The other endpoint gives the remaining terms. Squared distance stays smooth at coincident nodes. By Eq.~\eqref{eq:local}, $\dot e_i\le0$ at every maximizing edge. Thus $L$ cannot increase, even when several edges attain the maximum. The solution stays in the compact regular set $L\le L(0)<a$, so smoothness gives existence and uniqueness for all $t\ge0$.

The minimizing paths vary continuously with time, preserving the loop's free homotopy class. If $D(t)\to0$, the loop eventually lies in a strongly convex ball and hence was contractible initially. Summing Eq.~\eqref{eq:local} gives the nonnegative energy $E$ and its rate of change,
\begin{equation}
 E=K\sum_i e_i,\qquad \dot E=-\sum_i\|\dot x_i\|^2 .
 \label{eq:energy}
\end{equation}
The total dissipation is finite, so all speeds tend to zero along a sequence of times tending to infinity. Compactness gives a subsequence converging to an equilibrium. Its loop remains in the initial homotopy class because short geodesics continuously join corresponding points of uniformly close loops.

At equilibrium $u=-w$ at every node. If one edge has zero length, all do. Otherwise the segments have equal lengths and matching tangents. They form a smooth closed geodesic of length at most $NL(0)<Na$. For a contractible initial loop, Eq.~\eqref{eq:threshold} excludes this possibility. The limiting nodes therefore coincide. They also coincide whenever $D(t)\to0$, regardless of the threshold. In a sufficiently small strongly convex ball about their common limit, the maximum squared distance to the center cannot increase [Eq.~\eqref{trap}]. The subsequence enters arbitrarily small such balls, so the entire trajectory converges to the same point.

Conversely, if $s_0<Na$, choose a nonconstant contractible closed geodesic of length $0<\lambda<Na$. Divide it into $N$ equal arcs. Each has length $\lambda/N<a\le\rho$ and minimizes length uniquely. The pulls cancel at every vertex, giving a stationary counterexample. The infimum need not be attained. The strict edge bound allows equality at $Na=s_0$.

\begin{figure*}[t]
\includegraphics[width=\textwidth]{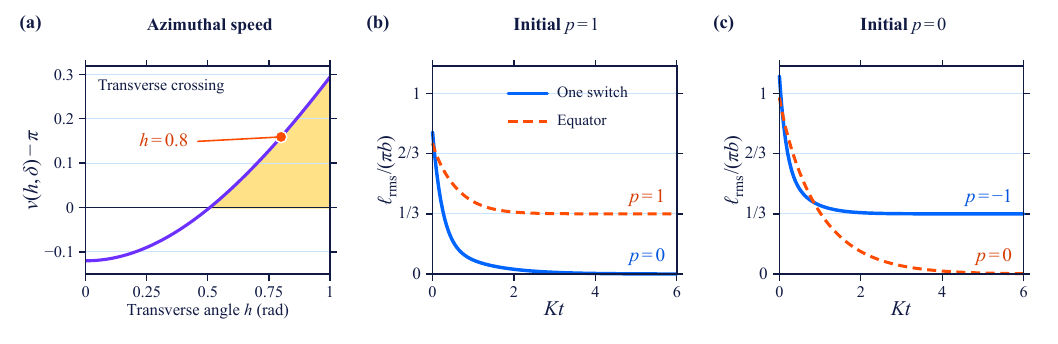}
\caption{\label{fig:switch}Identical initial azimuths can give opposite outcomes. The major and tube radii are $R=2$ and $r=1$, with inner radius $b=R-r$. (a) The transverse angle $h\in[0,1]$ is the meridional angle of a neighbor at azimuthal offset $\delta=\pi-0.12$. Here $v(h,\delta)$ is the initial azimuthal derivative along the geodesic from $(0,0)$ to $(\delta,h)$ parametrized on $[0,1]$. At the prescribed configuration, $v>\pi$ gives a transverse crossing of the cut locus. (b),(c) Six-node simulations with integer azimuthal winding number $p$ initially equal to $1$ and $0$, respectively. We plot the root mean square edge length $\ell_{\rm rms}=(\sum_i\ell_i^2/N)^{1/2}$ in units of $\pi b$ against dimensionless time $Kt$. Solid curves switch at the prescribed time $Kt=0.003$ with $h=0.8$. Dashed controls start on the inner equator with the same azimuths. Labels give the subsequent winding. OpenAI Codex assisted with the numerical and plotting code~\cite{SM}.}
\end{figure*}

For example, a unit round sphere of dimension at least two has $\rho=\pi$ and $s_0=2\pi$. The test holds up to $a=2\pi/N$. At equality the stationary equatorial polygon in Fig.~\ref{fig:loops}(a) lies exactly on the excluded boundary $L(0)=a$ for $N=8$.

\textit{Winding on a torus of revolution.}---Let $R>r>0$ be the major and tube radii, respectively, and $b=R-r$ the inner radius. Each node has coordinates $(\phi_i,y_i)$. The azimuth $\phi$ and meridional angle $y$ lie in $\mathbb R/(2\pi\mathbb Z)$, with $y=0$ on the inner equator. The positive $2\pi$-periodic function $f$ gives the distance to the axis of revolution. The metric is
\begin{equation}
 g=r^2dy^2+f(y)^2d\phi^2,\qquad f(y)=R-r\cos y .
 \label{eq:torus}
\end{equation}
Lift both angles continuously to $\mathbb R$ along the polygon. Their net changes are $2\pi W$, where $W=(p,q)\in\mathbb Z^2$ records the azimuthal and meridional winding numbers. The loop is contractible exactly when $W=(0,0)$. Along each geodesic segment, $f^2\phi'$ is constant, where a prime denotes differentiation with respect to the affine parameter $s\in[0,1]$. If this constant is nonzero, the azimuth is strictly monotone. Otherwise a nonconstant geodesic follows a meridian. Thus every nonconstant closed geodesic winds and $s_0=\infty$~\cite{Petrunin}. For every $N\ge3$ the test holds throughout $L(0)<\rho=\pi\min(b,r)$~\cite{Abresch,SM}. Summing lengths gives
\begin{equation}
 D\ge L\ge \frac{2\pi}{N}\sqrt{b^2p^2+r^2q^2}.
 \label{eq:bound}
\end{equation}
Azimuthal winding alone cannot predict synchronization. In Fig.~\ref{fig:loops}(b), $W=(0,0)$ and the ring synchronizes. The blue ring in Fig.~\ref{fig:loops}(c) also has $p=0$, but $q=1$. All eight nodes share one azimuth and divide a meridian into equal arcs. The two pulls at each node cancel, so the ring is stationary. The orange ring has $W=(1,0)$. With $b=r=1$, Eq.~\eqref{eq:bound} gives $L(t)\ge\pi/4$ for both rings in (c).

For $L<a$, Eq.~\eqref{eq:bound} requires $2\pi b|p|<Na$ for $(p,0)$ and $2\pi r|q|<Na$ for $(0,q)$. Equal steps along the inner equator or a meridian realize every allowed winding in the respective direction.

How much energy can a ring store while every edge remains short? Take $b=r$, $a=\rho$, and odd $N$. The allowed winding $p=(N-1)/2$ gives an equatorial equilibrium with
\begin{equation}
 \frac{E}{K\rho^2/2}=\frac{4p^2}{N}=\frac{(N-1)^2}{N}.
 \label{eq:ratio}
\end{equation}
This ratio grows linearly with $N$. To compare with the equal-weight energy bound in Ref.~\cite{Markdahl}, choose the cutoff parameter $\varepsilon=\rho/(2N)\in(0,\rho)$. Each edge has length $\rho(1-1/N)<\rho-\varepsilon$, yet $E>K(\rho-\varepsilon)^2/2$. Both inequalities hold initially for nearby rings of the same winding. Equation~\eqref{eq:local} keeps the cutoff inactive, and Eq.~\eqref{eq:bound} keeps the nodes separated.

\textit{Changes in winding.}---Even without the initial length bound, Eq.~\eqref{eq:test} holds on this torus if the trajectory stays regular at every finite time. Section~\ref{regular} proves this by taking limits of the edge tangents.

A regular initial state can evolve to a configuration where two minimizing geodesics join a pair of neighbors~\cite{Gravesen}. At the transverse crossings studied here, we follow the branch that becomes shorter. The nodes move continuously, but the loop can change discontinuously. These piecewise smooth trajectories satisfy Eq.~\eqref{eq:motion} almost everywhere. We use one-sided winding numbers at the crossing.

Fix $R>r>0$, $N\ge6$, and $K>0$. For each $W\in\{(1,0),(0,0)\}$, \emph{one open set of regular initial states leads to synchronization and another to persistent separation}. Within each class we can choose two arbitrarily close initial states with identical azimuths and opposite outcomes. These pairs approach the cut locus as their separation tends to zero.

Set $r=1$ by measuring lengths in tube radii. Near the inner equator the minimizing geodesic uses the azimuthal increment of smallest magnitude (Sec.~\ref{slip:strip}). At the switch place nodes 1 and 2 at $(0,0)$ and $(\pi,0)$ and their other neighbors at $(-\delta,h)$ and $(\pi+\delta,h)$, with $0<\delta<\pi$ and $0<h\le1$. To choose $\delta$, extend the calculation to $\delta=\pi$. Along the lifted geodesic from $(0,0)$ to $(\delta,h)$ with affine parameter $s\in[0,1]$, conservation of $f^2\phi'$ gives the initial azimuthal component $v(h,\delta)=\phi'(0)$ of its tangent,
\begin{equation}
 v(h,\delta)=\frac{\delta}{b^2\int_0^1 f(y(s))^{-2}\,ds}>\delta .
 \label{eq:gain}
\end{equation}
At the endpoint $h=0$ in Fig.~\ref{fig:switch}(a), $v(0,\delta)=\delta$. For $h>0$, choosing $\delta$ just below $\pi$ gives $v>\pi$. The lifted azimuthal difference $z=\phi_2-\phi_1\in\mathbb R$ then crosses $\pi$ with one-sided derivatives $2K(v-\pi)$ and $2K(v+\pi)$, both positive. The minimizing increment jumps from $+\pi$ to $-\pi$, decreasing $p$ by one. Integrating the incoming field briefly backward gives a regular initial state that reaches the switch.

To set the incoming winding to $p=1$ or $0$, set $y_j=h$ for $j=3,\ldots,N$ and space their lifted azimuths evenly from $\pi+\delta$ to $2\pi p-\delta$. For $p=1$ the switch removes the winding. The nodes enter an invariant rectangle of azimuthal width less than $\pi$ and synchronize. For $p=0$, choose $h$ small and $\delta$ sufficiently close to $\pi$. As $h\to0$ and $\delta\to\pi$, the outgoing increments approach those of a discrete heat flow on the equator. Derivative bounds near the crossing and Eq.~\eqref{eq:local} thereafter exclude a second switch (Sec.~\ref{slip:creation}). Equation~\eqref{eq:bound} then keeps the nodes separated with $p=-1$. Both outcomes persist under small perturbations (Sec.~\ref{slip:open}).

For each initial state above, keep the azimuths and set every meridional angle to zero. The initial azimuthal increments are unchanged. On the inner equator they obey the discrete heat equation and remain in $(-\pi,\pi)$. Each control retains its winding and has the opposite outcome [Fig.~\ref{fig:switch}]. These trajectories eventually stay in a compact regular subset of the strip around the inner equator. For a final azimuthal winding number $p_{\rm out}\in\mathbb Z$, the normalized root mean square edge length satisfies $\ell_{\rm rms}/(\pi b)\to 2|p_{\rm out}|/N$, giving $0$ or $1/3$ for six nodes (Sec.~\ref{controls}). On a flat torus of the same topology, every regular initial state retains its winding because the lifted edge vectors diffuse within a convex cell.

\textit{Beyond the ring.}---On a finite connected undirected graph with the same attraction summed over neighbors, a single cycle tracing a noncontractible loop prevents synchronization if its edges remain regular for all time. For a single cycle with trees attached, Sec.~\ref{trees} determines when the converse holds under a bound on total initial energy.

The simulations in Fig.~\ref{fig:switch} show why the final separation alone can be misleading. At $Kt=6$, the equatorial control in (b) and the trajectory that switches paths in (c) both have $\ell_{\rm rms}/(\pi b)\approx1/3$ (Table~\ref{tab:trials}). The first retains $p=1$. In the second, a single switch changes $p$ from $0$ to $-1$. Tracking the winding distinguishes these two histories.

\smallskip
\noindent\textit{AI Use Disclosure.}---The author proposed the conjecture and guided its generalization and testing. OpenAI Codex (GPT-6) assisted with mathematical reasoning, literature synthesis, drafting, numerical experiments, and figure code. The checks included independent derivations of the edge balance and crossing conditions, comparisons with the cited results, and numerical refinement as described in the Supplemental Material.
\par\smallskip
\noindent\textit{Data Availability.}---We give the initial conditions, numerical methods, and checks for both figures in the Supplemental Material~\cite{SM}. The ancillary files contain the data, code, and instructions for reproducing both figures.

\renewcommand{\bibliography}[1]{}

\clearpage
\onecolumngrid
\setcounter{page}{1}
\setcounter{section}{0}
\setcounter{equation}{0}
\setcounter{table}{0}
\setcounter{figure}{0}
\renewcommand{\theHequation}{supp.\arabic{equation}}
\renewcommand{\theHsection}{supp.\arabic{section}}
\renewcommand{\theHsubsection}{supp.\arabic{section}.\arabic{subsection}}
\renewcommand{\theHtable}{supp.\arabic{table}}
\setcounter{secnumdepth}{3}
\renewcommand{\theequation}{S\arabic{equation}}
\renewcommand{\thesection}{S\arabic{section}}
\renewcommand{\thesubsection}{\thesection.\arabic{subsection}}
\renewcommand{\thetable}{S\arabic{table}}
\renewcommand{\thepage}{S\arabic{page}}
\makeatletter
\renewcommand{\p@subsection}{}
\makeatother
\phantomsection
\pdfbookmark[0]{Supplemental Material}{supplement}
\begin{center}
{\large\bfseries Supplemental Material\par}
\vspace{3pt}
{\normalsize\itshape When Does Loop Topology Determine Synchronization?\par}
\end{center}

We use the notation of the main text. Each edge contributes once to the energy in Eq.~\eqref{eq:energy}.

\section{Regular trajectories and the geometry of a torus of revolution}
\label{regular}
\subsection{Regular trajectories that may approach the cut locus}

Parametrize each edge at constant speed on $[0,1]$. At a regular configuration the edges vary continuously with their endpoints, even when two nodes coincide. Thus the loops form a free homotopy on every interval of regular motion. The same argument applies separately to each cycle of a graph. If the diameter tends to zero, the polygon eventually lies in a strongly convex ball because compactness gives a uniform positive convexity radius. Joining each point of the loop to the center contracts the loop.

Suppose a classical solution remains regular at every finite time. Its limit points may include pairs of neighbors on each other's cut loci. By Eq.~\eqref{eq:energy}, there are times $t_n\ge0$, indexed by integers $n\ge1$, with $t_n\to\infty$ and $\sum_i\|\dot x_i(t_n)\|^2\to0$. At those times the initial edge tangents $\Log_{x_i}x_{i+1}\in T_{x_i}M$ have norms at most the diameter of $M$. The corresponding closed disk bundle over compact $M$ is compact. A common subsequence therefore gives limits for all positions and tangents. Smooth dependence of geodesics on these data gives uniform convergence of each edge and its tangent. By continuity of distance, each limiting segment still minimizes length.

Let $\sigma_i\colon[0,1]\to M$ be the limiting segment from vertex $i$ to $i+1$. Before passage to the limit, the logarithm toward vertex $i-1$ is the negative final tangent of the preceding segment. Since the velocities vanish along the subsequence, Eq.~\eqref{eq:motion} gives
\begin{equation}
 \sigma_i'(0)=\sigma_{i-1}'(1)\qquad (i\bmod N).
 \label{glue}
\end{equation}
This avoids evaluating the logarithm at a cut point. The segments form a constant loop or a smooth closed geodesic. The limit retains the initial free homotopy class because sufficiently close loops are homotopic by pointwise geodesic interpolation. Thus a contractible initial loop gives a constant limiting polygon if $s_0=\infty$.

Suppose the subsequence converges to a common point $x_*\in M$. Choose a strongly convex ball about $x_*$ on which $F\colon M\to[0,\infty)$, $F(x)=d_g(x,x_*)^2/2$, is geodesically convex. This is possible because the Hessian at the center equals the metric. Write $j\sim i$ when vertices $i$ and $j$ are adjacent. While all nodes lie in the ball, convexity along each incident edge gives
\begin{equation}
 \frac{d}{dt} F(x_i)
 \le K\sum_{j\sim i}\big[F(x_j)-F(x_i)\big].
 \label{trap}
\end{equation}
The right-hand side is nonpositive at every farthest vertex, so the upper right derivative of $\max_i F(x_i)$ is nonpositive. Once all vertices enter the ball, none can reach its boundary. The subsequence enters arbitrarily small such balls, proving convergence of the entire trajectory to $x_*$. This argument also works for the graph dynamics in Sec.~\ref{trees}.\par The equality $N\rho=s_0$ can occur with finite $s_0$. On the round real projective plane of curvature one, a projective line has length $\pi$ and lifts to a semicircle on the unit sphere. Every nonconstant closed geodesic follows a projective line, and the first contractible traversal goes twice around. Hence $s_0=2\pi$. The cut locus lies at distance $\rho=\pi/2$. Four nodes meet the threshold exactly. Five can balance on the double traversal with all edges shorter than $\rho$.

\subsection{Winding, length, and injectivity radius}
\label{torusgeo}

The torus in Eq.~\eqref{eq:torus} has coordinates $(f(y)\cos\phi,f(y)\sin\phi,r\sin y)$ in $\mathbb R^3$. Let $\gamma\colon[0,1]\to M$ be a piecewise smooth loop with parameter $s\in[0,1]$ and length $\operatorname{len}(\gamma)$. Its lift to the $(\phi,y)$ plane has displacement $2\pi(p,q)$. Since the plane is the universal cover, the loop is contractible exactly when $(p,q)=(0,0)$. Using $f\ge b$ and the Euclidean norm $\|\cdot\|_2$ gives
\begin{equation}
 \operatorname{len}(\gamma)
 =\int\sqrt{f(y)^2\phi'^2+r^2 y'^2}\,ds
 \ \ge\ \int\|(b\phi',r y')\|_2\,ds
 \ \ge\ 2\pi\sqrt{b^2p^2+r^2q^2}.
 \label{len}
\end{equation}
Here the integrals run from $0$ to $1$. For a polygon, $\operatorname{len}(\gamma)=\sum_i\ell_i\le N\ell_{\rm rms}\le NL$, which gives Eq.~\eqref{eq:bound}.

As shown in the main text, conservation of $f^2\phi'$ excludes nonconstant contractible closed geodesics. Thus any ring that remains regular at all finite times synchronizes exactly when $W=(0,0)$.

The inner equator and meridians have lengths $2\pi b$ and $2\pi r$, respectively. Both are geodesics, so Eq.~\eqref{len} gives $2\pi\min(b,r)$ as the shortest length of a nonconstant closed geodesic. The Gaussian curvature $-\cos y/[r f(y)]$ is at most $1/[r(R+r)]$. By the Rauch comparison theorem, the conjugate radius is at least $\pi\sqrt{r(R+r)}>\pi\min(b,r)$. Klingenberg's formula takes the smaller of the conjugate radius and half the shortest closed geodesic length~\cite{Abresch}. Hence $\rho=\pi\min(b,r)$.

\section{How a switch between shortest paths changes winding}
\label{slip:sec}

We construct two families of regular initial states on a torus of revolution. In the first, one switch changes the winding vector $W$ from $(1,0)$ to $(0,0)$, and the nodes converge to one point. This construction works on every such torus for $N\geq4$ and on a specific torus for $N=3$. In the second, one switch changes $W$ from $(0,0)$ to $(-1,0)$, and $D(t)\geq 2\pi b/N$ thereafter. This construction works on every such torus for $N\geq6$. Each outcome persists on an open set of initial states.

In both families, one edge reaches the cut locus in finite time. At the crossing, two minimizing geodesics join its endpoints. We verify that each branch minimizes length on its side of the crossing. The resulting trajectory is locally absolutely continuous, piecewise smooth, and satisfies Eq.~\eqref{eq:motion} almost everywhere. We write $W_{\rm in},W_{\rm out}\in\mathbb Z^2$ for the winding vectors immediately before and after the switch. This construction only specifies continuation at the transverse crossings studied here.

\subsection{Shortest paths near the inner equator}
\label{slip:strip}

In units of the tube radius, Eq.~\eqref{eq:torus} has $r=1$, $b=R-1>0$, and $f(y)=b+1-\cos y$.
Multiplying the metric by a positive constant preserves the minimizing geodesics, their affine parametrizations on $[0,1]$, and the coordinate components of the logarithms. Choose a strip of angular half-width $H\in(1,\pi/2)$ about the inner equator, using $y\in(-\pi,\pi]$ to represent the meridional angle. For two points in $|y|<H$, fix a real azimuthal increment $\delta$ congruent to the difference of their azimuths modulo $2\pi$. We first show that among all paths with this increment, including those that wind in the meridional direction, a unique geodesic minimizes length.

For any competing curve, keep $\phi$ fixed and apply the map $P\colon\mathbb R/(2\pi\mathbb Z)\to[-H,H]$ to the meridional angle, where
\begin{equation}
 P(y)=\max\{-H,\min\{H,\arcsin(\sin y)\}\}.
 \label{slip:fold}
\end{equation}
This map is $1$-Lipschitz in angular distance, fixes $[-H,H]$, and satisfies $f(P(y))\leq f(y)$. It cannot increase length. If the curve leaves the closed strip, the map strictly shortens it by eliminating meridional motion just beyond the boundary.

Extend $f$ from $[-H,H]$ to a smooth convex function $\bar f\colon\mathbb R\to(0,\infty)$. Choose a smooth even cutoff $\chi\colon\mathbb R\to[0,1]$ equal to one on $[-H,H]$ and supported in $(-\pi/2,\pi/2)$. Set $\bar f(0)=b$, $\bar f'(0)=0$, and $\bar f''(y)=\chi(y)\cos y$. The plane $\mathbb R^2$ with metric $dy^2+\bar f(y)^2\,d\phi^2$ is complete since $\bar f\geq b$. Its Gaussian curvature is $-\bar f''/\bar f\leq0$. By the Cartan--Hadamard theorem, a unique minimizing geodesic joins any two lifted endpoints. It has no conjugate points and depends smoothly on its endpoints.

Along this geodesic, let $s\in[0,1]$ be the affine parameter and $c\in\mathbb R$ the conserved azimuthal momentum. Primes denote derivatives with respect to $s$ for $\phi,y$ and with respect to $y$ for $\bar f$. The geodesic equations give
\begin{equation}
 \bar f(y)^2\phi'=c,\qquad
 y''=\bar f(y)\bar f'(y)(\phi')^2 .
 \label{slip:geo}
\end{equation}
If $c\ne0$, the lifted azimuth is strictly monotone. Since $\bar f'$ has the sign of $y$ away from zero, $y$ has no positive interior maximum or negative interior minimum. For $c=0$, the azimuth is constant and $y$ is affine. Thus $y$ stays between the minimum and maximum of $0,y(0),y(1)$. The lifted minimizer lies entirely in the original open strip. Every competing curve that stays in the strip lifts to a curve with the same endpoints in the plane. Equation~\eqref{slip:fold} rules out shorter or equally short competitors outside it.

Compare two admissible increments $\delta_1,\delta_2\in\mathbb R$ with $|\delta_1|<|\delta_2|$. Along the minimizer for $\delta_2$, multiply $\phi(s)-\phi(0)$ by $\delta_1/\delta_2$ and keep $y(s)$ fixed. The resulting path has increment $\delta_1$ and strictly smaller length. Reflection gives equal lengths for opposite increments. Thus the shortest paths use the lifts with the smallest absolute azimuthal increment. If this minimum is less than $\pi$, uniqueness and the absence of conjugate points imply that the pair is regular. At $\pi$ there are exactly two minimizing geodesics, with increments $+\pi$ and $-\pi$.

\subsection{A transverse crossing driven by two neighboring edges}
\label{slip:crossing}

Take $h\in(0,1]$ and $\delta\in(0,\pi]$. Along the lifted geodesic from $(0,0)$ to $(\delta,h)$, the conserved quantity in Eq.~\eqref{slip:geo} is $c=b^2v(h,\delta)$ because $v(h,\delta)=\phi'(0)$. Integrating $\phi'$ over $[0,1]$ gives Eq.~\eqref{eq:gain}.
The inequality is strict because $f\geq b$ along the geodesic and $f>b$ near its endpoint. For $h=0$ the minimizing segment stays on the inner equator and $v(0,\delta)=\delta$. For $h>0$, $v(h,\pi)>\pi$. For any fixed $b>0$ and $h\in(0,1]$, continuity in $\delta$ lets us choose $\pi/2<\delta<\pi$ with $v(h,\delta)>\pi$.

The three-node construction requires $\delta=\pi/2$. Take $b=1/100$ and $h=1$. Suppose $v=v(1,\pi/2)\leq\pi$. The constant geodesic speed $\ell$ satisfies $\ell\geq1$ because the endpoints differ by one in $y$. Since $0\leq y\leq1$, we have $y'(0)\geq0$ and $y''\geq0$. Therefore
\begin{equation}
 y'(0)=\sqrt{\ell^2-b^2v^2}>3/4,\qquad y(s)\geq 3s/4 .
 \label{slip:thin}
\end{equation}
For $s\geq1/3$, we have $y(s)\geq1/4$. Since $1-\cos(1/4)>1/100$, we obtain $f(y(s))>2b$ and hence $\phi'<v/4$ on that interval. On the remaining interval $\phi'\leq v$. Integration gives $\pi/2<v/3+(2/3)(v/4)=v/2\leq\pi/2$, a contradiction.

Measure time relative to the switch, writing $\tau\in\mathbb R$ for this shifted time. Thus $\tau=0$ at the switch and dots still denote time derivatives. In both constructions we choose $h,\delta$ as above with $v=v(h,\delta)>\pi$ and set
\begin{equation}
 x_1=(0,0),\quad x_2=(\pi,0),\quad
 x_3=(\pi+\delta,h),\quad x_N=(-\delta,h)
 \pmod{2\pi}.
 \label{slip:configuration}
\end{equation}
For $N=3$ the last two expressions agree since $\delta=\pi/2$. We choose the remaining positions so that only edge $(1,2)$ admits two minimizing geodesics. Let $z=\phi_2-\phi_1\in\mathbb R$ be the lifted azimuthal difference near $z(0)=\pi$. The increments $z$ and $z-2\pi$ define smooth vector fields $F_+$ and $F_-$ in a neighborhood of this configuration in $M^N$ by using the lifted geodesics in Eq.~\eqref{eq:motion}. Each field uses the opposite increment for the reversed edge and the unique minimizing geodesics on all other edges.

At the switch, nodes $N$ and $3$ contribute azimuthal velocities $-Kv$ at node $1$ and $Kv$ at node $2$, respectively. Along the two semicircles from node $1$ to node $2$ on the inner equator, $\phi'(0)=\pm\pi$. The derivatives of $z$ with respect to $\tau$ therefore satisfy
\begin{equation}
 \left.\dot z\right|_{F_+}=2K(v-\pi)>0,\qquad
 \left.\dot z\right|_{F_-}=2K(v+\pi)>0 .
 \label{slip:transverse}
\end{equation}
Integrate $F_+$ backward for a sufficiently short time $\eta>0$. For $-\eta\leq\tau<0$, we have $z<\pi$, so the incoming path with increment $z$ is uniquely minimizing. Thus $X(-\eta)$ in shifted time is a regular initial state whose forward trajectory reaches the cut locus after time $\eta$. Integrating $F_-$ forward gives $z>\pi$ for all sufficiently small positive $\tau$, so the outgoing path with increment $z-2\pi$ is then uniquely minimizing. The nodes move continuously through the crossing.

\subsection{Loss of winding followed by complete synchronization}
\label{slip:loss}

Set $y_j=h$ for each node $j\in\{3,\ldots,N\}$. For $N\geq4$, let $k=N-3\geq1$ count the edges from node $3$ through node $N$ in increasing order. Choose the lifted azimuths
\begin{equation}
 \phi_j=\pi+\delta+(j-3)\frac{\pi-2\delta}{k},\qquad 3\leq j\leq N .
 \label{slip:losschain}
\end{equation}
These azimuths run from $\pi+\delta$ to $2\pi-\delta$ with successive increments in $(-\pi,0)$. For $N=3$, take $\phi_3=3\pi/2$, $b=1/100$, and $h=1$ as in Eq.~\eqref{slip:thin}. Only edge $(1,2)$ reaches the cut locus. As $\tau\uparrow0$, the incoming azimuthal increments sum to
\begin{equation}
 \pi+\delta+(\pi-2\delta)+\delta=2\pi ,
 \label{slip:inloss}
\end{equation}
where the chain from node $3$ to node $N$ contributes zero for $N=3$. The outgoing branch replaces $+\pi$ by $-\pi$, reducing the sum to zero. The meridional increments telescope in the strip. Hence $W_{\rm in}=(1,0)$ and $W_{\rm out}=(0,0)$.

At a sufficiently small time $\tau_1>0$ after the switch, lift node $1$ to $\phi_1+2\pi$. All nodes with labels greater than $2$ then have azimuths strictly between $\phi_2$ and $\phi_1+2\pi$. The span is $2\pi-z<\pi$. Enclose the nodes in a closed rectangle within the lifted strip whose azimuthal width is less than $\pi$ and whose meridional interval contains zero. By Sec.~\ref{slip:strip}, the shortest path between any two points in this rectangle stays inside it. At any boundary node the tangents toward both neighbors point inward or lie along the boundary. The rectangle is therefore forward invariant and keeps the trajectory in a compact regular region. Since $W_{\rm out}=(0,0)$, Sec.~\ref{torusgeo} gives convergence to one point.

\subsection{Creation of winding followed by persistent separation}
\label{slip:creation}

Fix $b>0$ and $N\geq6$, so the chain from node $3$ to node $N$ has $k=N-3\geq3$ edges. For each sufficiently small $h>0$, Eq.~\eqref{eq:gain} and continuity allow us to choose $\pi-h<\delta=\delta(h)<\pi$ with $v(h,\delta)>\pi$. Keep the neighbors in Eq.~\eqref{slip:configuration} and lift the chain by setting
\begin{equation}
 \phi_j=\pi+\delta-(j-3)\frac{\pi+2\delta}{k},\qquad
 y_j=h,\qquad 3\leq j\leq N .
 \label{slip:gainchain}
\end{equation}
The last node has azimuth $-\delta$, and each increment along this chain lies in $(-\pi,0)$. Equation~\eqref{slip:transverse} still holds, and every edge except $(1,2)$ remains regular at the switch. The incoming increments now sum to $\pi+\delta-(\pi+2\delta)+\delta=0$. The switch lowers the sum to $-2\pi$, so $W_{\rm in}=(0,0)$ and $W_{\rm out}=(-1,0)$. We now show that no further switch occurs.

For the outgoing branch, set $\phi_1=2\pi$, $\phi_2=\pi$ at $\tau=0$ and use Eq.~\eqref{slip:gainchain} for the remaining azimuths. Extend the lifts to indices $i\in\mathbb Z$ by $\phi_{i+N}=\phi_i-2\pi$ and $y_{i+N}=y_i$. The real azimuthal increments $d_i=\phi_{i+1}-\phi_i$ are then $N$-periodic in $i$. Evolve each lifted node using the $\Log$ vectors to its two neighbors in the complete plane of Sec.~\ref{slip:strip}. This auxiliary field is smooth even at $|d_i|=\pi$. It projects to the required flow whenever $|d_i|<\pi$ and $|y_i|<H$ for all $i$.

As $h\to0$ and $\delta\to\pi$, the lifted configuration at the switch approaches the inner equator. The limiting solution remains on that equator. For $\tau\geq0$, its increment vector $d^0=(d_1^0,\ldots,d_N^0)\in\mathbb R^N$ satisfies the discrete heat equation
\begin{align}
 \dot d_i^0 &= K(d_{i-1}^0-2d_i^0+d_{i+1}^0),\nonumber\\
 d^0(0)&=\bigl(-\pi,\ \pi,\
 \underbrace{-3\pi/k,\ldots,-3\pi/k}_{k\ \text{entries}},\ \pi\bigr).
 \label{slip:heat}
\end{align}
Let $A_N\in\mathbb R^{N\times N}$ be the adjacency matrix of the ring. The solution operator $e^{-2K\tau}e^{K\tau A_N}$ has unit row sums because every node has two neighbors. Connectivity makes every entry strictly positive for $\tau>0$. Thus each increment lies strictly between the smallest and largest initial increments, so $|d_i^0(\tau)|<\pi$ for every $\tau>0$.

This bound has no uniform margin as $\tau\downarrow0$ for increments that start at $\pm\pi$. For those increments, Eq.~\eqref{slip:heat} gives
\begin{equation}
 \dot d_1^0(0)=4K\pi,\qquad
 \dot d_2^0(0)=\dot d_N^0(0)=-3K\pi(1+1/k).
 \label{slip:deriv}
\end{equation}
For $k\geq4$ the middle increments start strictly inside the interval. For $k=3$, $d_3^0(0)=d_4^0(0)=d_5^0(0)=-\pi$, and
\begin{equation}
 \dot d_3^0(0)=\dot d_5^0(0)=2K\pi,\qquad
 \dot d_4^0(0)=0,\qquad \ddot d_4^0(0)=4K^2\pi .
 \label{slip:six}
\end{equation}
For $k=3$ and $h>0$, symmetry still gives $\dot d_4(0)=0$ exactly. Nodes $3,4,5,6$ have the same meridional angle and equally spaced lifted azimuths. Reflection about the meridian at node $4$ interchanges its two neighbors, so their azimuthal contributions cancel. The same holds at node $5$.

Fix a finite time $T>0$. Smooth dependence on the initial data ensures that the lifted solution exists on $[0,T]$ for sufficiently small $h$ and satisfies $|y_i|<H$ throughout. The increments and their first two time derivatives converge uniformly to their limiting values. Choose $\tau_0\in(0,T)$ so small that the derivatives with nonzero limits in Eqs.~\eqref{slip:deriv} and \eqref{slip:six} retain their signs on $[0,\tau_0]$ for all sufficiently small $h$. For $k=3$, $\ddot d_4$ stays positive there and $\dot d_4(0)=0$, so $d_4$ increases from its initial value greater than $-\pi$. Reduce $\tau_0$ if necessary so that no increment reaches the opposite endpoint and those initially interior in the limit stay interior. Hence $|d_i(\tau)|<\pi$ for $0<\tau\leq\tau_0$. On $[\tau_0,T]$, the limiting increments stay a positive distance from both endpoints by compactness. Uniform convergence gives the same strict inequalities for the actual increments when $h$ is sufficiently small.

At $T$ the limiting edge lengths are $b|d_i^0(T)|<\pi b$. Thus $L(T)<\pi b$ for sufficiently small fixed $h$. While the trajectory remains regular, Eq.~\eqref{eq:local} prevents the longest edge from growing. By Sec.~\ref{slip:strip}, at a positive meridional maximum the neighboring tangents point toward smaller or equal $y$, and the reverse holds at a negative minimum. This confines all $y_i$ to the interval spanned by zero and their values at $T$. Since $f\geq b$, we have $b|d_i|\leq\ell_i$, so $|d_i|\leq L(T)/b<\pi$ up to any possible next switch. These bounds keep the projected trajectory in a compact regular set and ensure continuation without further switches. Equation~\eqref{eq:bound} gives $D\geq2\pi b/N$ for every $\tau>0$, including in physical units with $b=R-r$.

\subsection{Open sets of initial states}
\label{slip:open}

Fix either construction with $h>0$ and $\delta<\pi$. Locally, two minimizing geodesics join the endpoints of edge $(1,2)$ precisely on the smooth hypersurface $z=\pi$. Near the crossing, both directional derivatives of $z$ in Eq.~\eqref{slip:transverse} have a uniform positive lower bound, and every other edge remains regular. For the incoming flow the implicit function theorem gives a unique nearby crossing time that depends smoothly on the state at $-\eta$. Choose $\eta$ and the neighborhood small enough that the incoming trajectory stays on its minimizing branch until the crossing. The outgoing field carries it immediately across the hypersurface. The crossing position and the state a short fixed time later depend continuously on the initial state. Both one-sided winding vectors persist because winding is locally constant on regular configurations.

For loss of winding, slightly enlarge the rectangle at $\tau_1$ while keeping its width below $\pi$ and its meridional interval inside the strip. Nearby trajectories enter that rectangle and synchronize. For creation of winding, transversality excludes a second switch for a short interval after the crossing. The remaining segment of the reference trajectory up to $T$ is compact and regular, so nearby solutions follow it without a second switch. They still satisfy $L(T)<\pi b$ and $\max_i|y_i(T)|<H$, so the argument for later times applies. Each construction therefore applies on a nonempty open subset of $M^N$. For $N\geq6$ and $K>0$, both open sets exist on every torus of revolution.

\section{Rings with the same initial azimuths}
\label{controls}
\subsection{Equatorial controls}

For each construction in Sec.~\ref{slip:sec} with $N\ge6$, keep the same ring, torus, and coupling. At $\tau=-\eta$, form a control by keeping the azimuths and setting all meridional angles to zero. Multiplying every $y_i$ by a common factor in $[0,1]$ preserves the azimuthal increment $d_i\in(-\pi,\pi)$ on each edge by Sec.~\ref{slip:strip}. Thus the initial loops lie in the same homotopy class. The inner equator is invariant because the forces there are purely azimuthal. While the control remains regular, its increments satisfy
\begin{equation}
 \dot d_i=K(d_{i-1}-2d_i+d_{i+1}),\qquad
 \sum_{i=1}^N d_i=2\pi p .
 \label{controlheat}
\end{equation}
The discrete heat equation preserves the initial bound $\max_i |d_i|<\pi$, so the control never switches paths. All nonconstant modes decay, and $d_i\to2\pi p/N$. The control synchronizes for $p=0$ and stays separated for $p=1$, reversing the outcome of each switching trajectory.

Each control has a neighborhood with the same initial winding and strict bounds $L<\pi b$ and $\max_i|y_i|<H$, in the units of Sec.~\ref{slip:strip}. At either end of the interval spanned by zero and the meridional angles, the forces point inward or are tangent to the boundary by Sec.~\ref{slip:strip}. Thus the angles stay in the strip. With $t=\tau+\eta\ge0$ measured from the initial state, Eq.~\eqref{eq:local} gives $b|d_i|\le L(t)\le L(0)<\pi b$ throughout regular motion. These bounds keep every trajectory in a compact subset of the regular domain, so Sec.~\ref{regular} gives the same outcome throughout the neighborhood. Let $h\downarrow0$ and $\delta\uparrow\pi$ as in Sec.~\ref{slip:creation}. Choosing $\eta\downarrow0$ sufficiently fast makes the initial meridional angles uniformly small. The paired initial states become arbitrarily close, with identical azimuths, as edge $(1,2)$ approaches the cut locus.

\subsection{Limiting edge length}

Consider a trajectory that remains in a compact regular subset of the strip after some finite time. Let $p_{\rm out}\in\mathbb Z$ be its azimuthal winding from then on. The vector field and its derivative are bounded on this set, so the squared speed is uniformly continuous. Its time integral is finite by Eq.~\eqref{eq:energy}. Thus the speed tends to zero, and every accumulation point as $t\to\infty$ is stationary. If the nodes do not all coincide at equilibrium, the edges join by Eq.~\eqref{glue} to form a closed geodesic in the strip. A meridian cannot close within the strip. For nonzero azimuthal momentum, Eq.~\eqref{slip:geo} excludes a positive maximum or negative minimum of $y$, so the geodesic lies on the inner equator. Its equal edges have length $2\pi b|p_{\rm out}|/N$. For $p_{\rm out}=0$ all edges have zero length at equilibrium. All accumulation points thus give the same edge length, so compactness yields, in physical units,
\begin{equation}
 \lim_{t\to\infty}\frac{\ell_{\rm rms}(t)}{\pi b}
       =\frac{2|p_{\rm out}|}{N}
 \label{rmslimit}
\end{equation}
for both the switching trajectories and their controls. This gives the levels $0$ and $1/3$ in the six-node examples.

\subsection{Conservation of winding on a flat torus}

Let $d\ge1$ be an integer and $\Lambda\subset\mathbb R^d$ a full-rank lattice. On the flat torus $\mathbb R^d/\Lambda$, let $\Delta_i\in\mathbb R^d$ be the shortest displacement representing $x_{i+1}-x_i$ modulo $\Lambda$. At a regular configuration, each $\Delta_i$ lies inside the Voronoi cell of the origin, strictly closer to zero than to any other lattice point. The sum $\sum_i \Delta_i\in\Lambda$ records the winding. Identifying tangent spaces with $\mathbb R^d$, we have $\dot x_i=K(\Delta_i-\Delta_{i-1})$ and $\dot \Delta_i=K(\Delta_{i-1}-2\Delta_i+\Delta_{i+1})$ while the configuration is regular. The heat equation preserves the sum and keeps all displacements in the convex hull of their initial values. This compact set lies inside the open cell, so no switch occurs. The displacements converge to their common average. If the sum is nonzero, the nodes stay separated. If it vanishes, the displacements define a closed polygon in $\mathbb R^d$ whose vertices obey the heat equation and converge to their average.

\section{Networks with one cycle}
\label{trees}

Let $G=(V,\mathcal E)$ be a finite connected undirected simple graph with vertex set $V$ and edge set $\mathcal E$. Assume it has exactly one simple cycle, with $m\in\{3,4,\ldots\}$ vertices. Every other edge belongs to a tree rooted on the cycle. For a configuration $X=(x_i)_{i\in V}\in M^V$, use the same coupling $K>0$ on every edge. For $0<a\le\rho$, the dynamics, total energy $E$, and initial energy bound are
\begin{equation}
 \dot x_i=K\sum_{j\sim i}\Log_{x_i}x_j,\qquad
 E(X)=\frac K2\sum_{\{i,j\}\in\mathcal E}d_g(x_i,x_j)^2,\qquad
 E(X(0))<\frac{Ka^2}{2}.
 \label{graphenergy}
\end{equation}
The first variation gives $\dot X=-\nabla E$, where the gradient uses the product metric on $M^V$. Energy decay bounds each edge length by $\sqrt{2E(X(0))/K}<a$, so the solution stays in a compact regular set. This argument applies to any connected graph under the same bound. The loop on each cycle retains its free homotopy class, so a single noncontractible loop precludes synchronization. For the one-cycle graph, consider the test in Eq.~\eqref{eq:test} with the loop on the cycle and the diameter of all nodes. Under Eq.~\eqref{graphenergy} this test holds for every initial state if and only if $\sqrt m\,a\le s_0(M,g)$. The factor $\sqrt m$ comes from the bound on total energy and applies even without the attached trees.

To prove sufficiency, suppose the loop on the unique cycle is contractible. At equilibrium, a leaf coincides with its parent because the single logarithm at the leaf vanishes. The leaf then exerts no force on the parent. Removing one leaf at a time reduces the graph to a cycle in equilibrium. If its vertices do not all coincide, its edges form equal segments of a nonconstant contractible closed geodesic of length $\lambda>0$. Its energy $K\lambda^2/(2m)$ equals the total energy, so Eq.~\eqref{graphenergy} implies $\lambda<\sqrt m\,a$. If $\sqrt m\,a\le s_0$, every equilibrium in the trajectory closure therefore lies on the diagonal. Energy dissipation gives a subsequence approaching one such point, and Eq.~\eqref{trap} gives convergence of all vertices to that point.

Conversely, if $s_0<\sqrt m\,a$, choose such a geodesic with $\lambda<\sqrt m\,a$ and place the cycle vertices at equal intervals along it. Each segment minimizes length uniquely since $\lambda/m<a/\sqrt m\le\rho$. Place every node of each attached tree at its root. The result is a stationary counterexample satisfying Eq.~\eqref{graphenergy}. Removing leaves in the same way proves synchronization on a tree under this bound. On graphs with several independent cycles, three or more incident forces can balance without pairwise tangent matching, so this argument gives no general converse.

The energy bound alone can force contractibility. A loop of length less than $2\rho$ lies in the open normal ball of radius $\rho$ about any of its points, since the shorter arc to any other point has at most half the total length. The loop contracts radially in this ball. By Cauchy--Schwarz and Eq.~\eqref{graphenergy}, the cycle length is strictly less than $\sqrt m\,a$. Hence all admissible loops are contractible when $\sqrt m\,a\le2\rho$, in particular for $m\le4$.

\section{Methods for Figs. 1 and 2}
\label{methods}

\textit{Figure 1.} Label the eight vertices by $j=0,\ldots,7$ and define the sampling angles $\alpha_j=2\pi j/8\in[0,2\pi)$. In panel (a) we place the nodes at these azimuths on the equator. In (b) and (c) we set $R=2$, $r=b=1$. In (b) the node coordinates are $(\phi_j,y_j)=(-\pi/2+0.67\cos\alpha_j,1.91+0.94\sin\alpha_j)$. The orange ring in (c) has $(\phi_j,y_j)=(0.10+\alpha_j,1.39)$. We close it at the lifted azimuth $0.10+2\pi$. The maximum edge lengths computed from the geodesic boundary value problems are $1.40160$ and $1.39512$, respectively, rounded up. Since $f\le3$, straight segments in the lifted coordinates give trial paths of length at most $2\sin(\pi/8)\sqrt{(3\times0.67)^2+0.94^2}<\pi$ in (b) and $3\pi/4$ for the orange ring. Each trial path deforms to the minimizing geodesic inside a normal ball with fixed endpoints, preserving the winding.

The blue diamonds in (c) lie at $(\phi_j,y_j)=(-0.515,y_0+\alpha_j)$, where $y_0\simeq0.77035109$ radians sets the position of the first node. We close the ring at $y_0+2\pi$. Each meridional arc has length $\pi/4<\rho$ and is the unique shortest path between its endpoints. The shorter meridional arc between any two nodes has length at most $\pi$. For opposite nodes, every connecting path changes the lifted meridional angle by at least $\pi$ in magnitude and hence has length at least $\pi$ by Eq.~\eqref{eq:torus}. Thus $D(t)=\pi$ even though all azimuths agree.

\textit{Figure 2.} We take $R=2$, $r=b=1$, and $\delta=\pi-0.12$. In (a) we vary the meridional angle $h\in[0,1]$, with $v(0,\delta)=\delta$. The zero of $v(h,\delta)-\pi$ marks a change in the sign of the incoming velocity difference in Eq.~\eqref{slip:transverse}. This local condition gives no global synchronization threshold. For (b) and (c) we set $N=6$, $K=1$, and $h=0.8$ at the switch, giving $v(0.8,\pi-0.12)=3.30052448$. We use Eq.~\eqref{slip:configuration} with Eq.~\eqref{slip:losschain} for incoming $p=1$ and Eq.~\eqref{slip:gainchain} for $p=0$. From the switch we integrate backward by $0.003$ along the incoming field and forward by $5.997$ along the outgoing field. Elapsed time $t$ starts at the resulting regular initial state, so $Kt\in[0,6]$. We assign the outgoing winding at the prescribed switch time $Kt=0.003$. For each equatorial control we keep the initial azimuths and solve Eq.~\eqref{controlheat} by a matrix exponential.

\textit{Numerical checks for Fig. 2.} We solve Eq.~\eqref{slip:geo} on $[0,1]$ by collocation with SciPy's \texttt{solve\_bvp}. Each edge contributes its initial tangent at the first endpoint and the negative of its final tangent at the second. We integrate the node equations with DOP853 and dense output. The first run uses a boundary value solver tolerance of $4\times10^{-7}$ and a relative tolerance of $2\times10^{-8}$ for time integration. The second uses $10^{-8}$ and $2\times10^{-10}$, respectively. In each run the absolute tolerance for time integration is one twentieth of the relative tolerance. We compare the runs at 149 sample times per trajectory. At every sample apart from the prescribed switch, $|d_i|<\pi$ and $|y_i|<1.2$. Energy decreases within numerical tolerance. The sampled values of $\ell_{\rm rms}/(\pi b)$ differ by less than $1.8\times10^{-9}$ between runs. This comparison measures sensitivity to the tolerances and gives no rigorous error bound.

\begin{table}[h]
\caption{\label{tab:trials}Six-node examples. The middle column gives the first sampled $Kt$ after the switch at which $L<\pi$ on the switching trajectory. The last two columns give $\ell_{\rm rms}/(\pi b)$ at $Kt=6$.}
\begin{ruledtabular}
\begin{tabular}{ccccc}
Initial $p$ & Outgoing $p$ & First sampled $Kt$ & Switched trajectory & Equatorial control\\
\hline
$1$ & $0$ & $0.02091$ & $0.000489$ & $0.333337$\\
$0$ & $-1$ & $0.15000$ & $0.333336$ & $0.002289$\\
\end{tabular}
\end{ruledtabular}
\end{table}

The solver follows prescribed lifts, so the samples in Table~\ref{tab:trials} cannot exclude another switch between recorded times. The proof in Sec.~\ref{slip:creation} assumes sufficiently small $h$ and a corresponding choice of $\delta$. It does not establish that these finite parameter values meet its assumptions.

\textit{Use of computational tools.} OpenAI Codex (GPT-6) assisted with the proofs, comparisons with prior work, programming, and the execution and analysis of the numerical tests. The Python scripts compute the plotted coordinates from the geodesic equations, initial data, and numerical trajectories. They compare the two runs, check the equatorial solutions separately, and test the bounds on the lifted increments at the sample times.
\end{document}